\documentclass{amsart}
\usepackage{amsmath,amsfonts,amssymb,enumerate,mathrsfs,mathtools,amscd}

\newcommand{\R}{\mathbb{R}}                   
\newcommand{\C}{\mathbb{C}}                   
\newcommand{\AR}{\mathcal{A{\!}R}}            
\newcommand{\Int}{\mathrm{Int}}
\newcommand{\vp}{\varphi}
\newcommand{\Sg}{\Sigma}
\newcommand{\ve}{\varepsilon}
\newcommand{\wt}{\widetilde}
\newcommand{\wh}{\widehat}
\newcommand{\G}{\Gamma}

\theoremstyle{plain}
\newtheorem{theorem}{Theorem}[section]
\newtheorem{proposition}[theorem]{Proposition}

\theoremstyle{definition}

\numberwithin{equation}{section}

\begin{document}

\title[Arc-analytic defining functions and Krull dimension]{Arc-analytic defining functions and Krull dimension of globally subanalytic arc-symmetric sets}

\author{Janusz Adamus}
\address{Department of Mathematics, The University of Western Ontario, London, Ontario, Canada N6A 5B7}
\email{jadamus@uwo.ca}
\thanks{Research was partially supported by the Natural Sciences and Engineering Research Council of Canada}

\subjclass[2020]{Primary 32B20. Secondary 14P15, 32B25}
\keywords{subanalytic geometry, globally subanalytic set, arc-symmetric set, Nash subanalytic set, arc-analytic function, Krull dimension, $\AR$-topology}

\begin{abstract}
We construct an arc-symmetric globally subanalytic subset of the four-torus which admits local subanalytic arc-analytic defining functions at every point but no global one. We then construct a globally subanalytic arc-symmetric subset of $S^9$ which admits no such local defining function at some of its points. Finally, we prove that every globally subanalytic arc-symmetric set of dimension at least three has infinite Krull dimension in the $\AR$-topology of the ambient manifold.
\end{abstract}
\maketitle


\section{Introduction}
\label{sec:intro}

This note is concerned with the study of subanalytic arc-symmetric sets and arc-analytic functions.
Since their introduction by Kurdyka~\cite{Ku}, arc-analytic functions have become ubiquitous in real algebraic and analytic geometry. In the semialgebraic setting their behaviour is relatively well understood, and they give rise to a rich and elegant theory (see~\cite{Ku,AS1,AS2,AACV} and the references therein).
In particular, it is known that every semialgebraic arc-symmetric set is the zero-set of a semialgebraic arc-analytic function (\cite[Thm.\,1]{AS1} and~\cite[Thm.\,7.1]{AACV}). It has long been expected that a similar result should hold in the subanalytic setting.

The main result of the present note is a construction of an arc-symmetric Nash globally subanalytic set, which cannot be realized as the zero-set of an arc-analytic globally subanalytic function (see Proposition~\ref{prop:no-global-zero-set} below). Local description of an arc-symmetric Nash globally subanalytic set by an arc-analytic function follows from~\cite[Cor.\,5.3 and Thm.\,6.1]{A}. However, the construction from Proposition~\ref{prop:no-global-zero-set} gives rise to an example of a non-Nash arc-symmetric globally subanalytic set, which does not admit even a local description as the zero-set of a subanalytic arc-analytic function around some of its points (Proposition~\ref{prop:no-local-zero-set}). Both examples are based on the phenomenon that a short transcendental arc in a real analytic manifold can be arc-symmetrically dense in this manifold. This fact is also at the core of our third result, Proposition~\ref{prop:Krull-dim} asserting that the Krull dimension in the subanalytic $\AR$-topology of sets of Euclidean dimension greater than two is infinite.
\smallskip

Recall that a subset $E$ of a real analytic manifold $M$ is called \emph{subanalytic}, when for every point $p\in M$ there are an open neighbourhood $U$ and a semianalytic set $X$ in another manifold $N$, such that $E\cap U=\pi(X)$, where $\pi:N\to M$ is a proper real analytic map. A subanalytic set of pure dimension $d$ is \emph{Nash subanalytic} if, locally at every point, it is contained in a real analytic set of dimension $d$.

We say that $E\subset M$ is \emph{arc-symmetric}, when for every analytic arc $\gamma:I\to M$ on some open interval $I$, $\Int(\gamma^{-1}(E))\neq\varnothing$ implies $\gamma(I)\subset E$. (Here and throughout $\Int(X)$ denotes the Euclidean interior of the set $X$.)
A function $f:M\to\R^n$ is called \emph{arc-analytic}, if $f\circ\gamma$ is a real analytic function for every analytic arc $\gamma:I\to M$. It is called a \emph{subanalytic function}, if its graph $\G_f$ is a subanalytic subset of $M\times\R^n$.

For any positive integer $n$, let $v_n:\R^n\to\R^n$ denote the semialgebraic map
\[
(x_1,\dots,x_n)\ \mapsto\ \left(\frac{x_1}{\sqrt{1+x_1^2}},\dots,\frac{x_n}{\sqrt{1+x_n^2}}\right)\,.
\]
We say that a set $E\subset\R^n$ is \emph{globally subanalytic} if its image $v_n(E)$ is subanalytic in $\R^n$. Since $v_n$ is an analytic isomorphism onto the bounded open set $(-1,1)^n$, it follows that globally subanalytic sets are subanalytic. The importance of the class of globally subanalytic sets stems from the fact that they form an o-minimal structure (see, e.g., \cite{vDD,vDDM}).
O-minimality is responsible for several finiteness properties, such as existence of finite stratifications.
In particular, it has been shown in \cite{A} (emulating the semialgebraic case established in~\cite{Ku}) that every connected globally subanalytic real analytic submanifold $M$ of $\R^n$ admits a Noetherian topology, whose closed sets are precisely the arc-symmetric subsets of $M$ globally subanalytic in the ambient $\R^n$.
\smallskip

Let $M$ be a connected, globally subanalytic, real analytic submanifold of $\R^n$. We shall call the above topology the \emph{$\AR$-topology} on $M$, and the globally subanalytic arc-symmetric subsets of $M$ will be called its \emph{$\AR$-closed} sets. The $\AR$-closed sets are closed in the Euclidean topology on $M$, by subanalytic curve selection. We write $\overline{X}^\AR$ for the $\AR$-closure of a set $X\subset M$. A nonempty $\AR$-closed set is \emph{$\AR$-irreducible} if it cannot be written as the union of two proper $\AR$-closed subsets. We refer the reader to \cite{A} for details on subanalytic $\AR$-topology.


\section{Obstructions to arc-analytic defining equations}
\label{sec:no-zero-sets}

For a subanalytic set $E$, put
\[
\Sg(E)\,=\,\{p\in E\,:\,E_p\mathrm{\ is\ not\ a\ real\ analytic\ set\ germ}\}\,.
\]
For a subanalytic function $f:M\to\R$ on a real analytic manifold $M$, denote by $S(f)$ the non-analyticity locus of $f$. That is,
\[
S(f)=\{x\in M: f_x\mathrm{\ is\ not\ a\ germ\ of\ a\ real\ analytic\ function}\}\,.
\]
Our construction below is based on a deep result of Kurdyka-Parusi{\'n}ski~\cite{KP} asserting that for a bounded subanalytic arc-analytic function $f$, the set $S(f)$ is an arc-symmetric subset of $M$.
It also follows from the fundamental characterization of subanalytic arc-analytic functions as locally blow-analytic, due to Bierstone-Milman~\cite{BM}, that $\dim{S(f)}\leq\dim{M}-2$.

\begin{proposition}
\label{prop:no-global-zero-set}
The four-torus $M=(S^1)^4$ contains an $\AR$-irreducible Nash globally subanalytic set $E$ of pure dimension three, such that no globally subanalytic arc-analytic function on $M$ has zero-set $E$. Moreover,
\[
\dim\Sg(E)=1,\qquad{\overline{\Sg(E)}}^\AR\varsubsetneq E,\qquad\dim{\overline{\Sg(E)}}^\AR=\dim E\,.
\]
\end{proposition}

\begin{proof}
Write $M=T\times S^1$, where $T=(S^1)^3$, and set $\alpha=\sqrt{2}$, $\beta=\sqrt{3}$.
Consider the real analytic chart on $T$, $\Phi:\R^3\supset U\to T$, defined as
\[
\Phi(s,x,y)=(e^{is},e^{i(\alpha s+x)},e^{i(\beta s+y)})\,,
\]
where
\[
U=\{(s,x,y)\in\R^3:|s|<2,|x|<1,|y|<1\}\,.
\]
At a point $z=(z_1,z_2,z_3)\in\Phi(U)$, the coordinate $z_1$ determines $s$ uniquely, and the other two then determine $x$ and $y$.
For $w\in S^1\subset\C$ put
\[
r=r(w)=\tfrac{1}{3}\mathrm{Im}(w)\qquad\mathrm{and}\qquad B=\{r=0\}=T\times\{1,-1\}\,.
\]
Consider the surface
\[
K=\{(s,h,k)\in\R^3:s^2+(h^2-4)^2+k^2=1,\ h>0\}\,.
\]
It is analytically diffeomorphic to $S^2$ via $(s,h,k)\mapsto(s,h^2-4,k)$.
Since $\sqrt{3}\leq h\leq\sqrt{5}$ and $|s|,|k|\leq1$ on $K$, we have $(s,rh,rk)\in U$ and the map
\[
\vp:K\times S^1\longrightarrow M,\qquad (s,h,k,w)\,\mapsto\,(\Phi(s,rh,rk),w)
\]
is well defined. Put
\[
E_0=\varphi(K\times S^1)\qquad\mathrm{and}\qquad E=E_0\cup B\,.
\]
Both sets are compact and globally subanalytic, since $\vp$ is real analytic on a compact real analytic manifold.

Over the complement of $B$ we can recover $h=x/r$ and $k=y/r$, so $\vp$ restricts to an analytic embedding there. Thus, $E\setminus B$ is a three-manifold.
As the image of a three-dimensional set, $\dim E_0\leq3$, and $B$ itself is a three-manifold. Hence, $E$ has pure dimension three.

For every $(z^0,w^0)\in E$ with $z^0\in\Phi(U)$, clearing denominators in the defining equation of $K$ shows that near the point $(z^0,w^0)$ the set $E$ is contained in the analytic hypersurface
\[
r\left[(x^2-4r^2)^2+y^2r^2+(s^2-1)r^4\right]=0\,,
\]
where $(s,x,y)$ are understood as functions of $z\in T$ via $\Phi^{-1}$.
Outside the chart, $E$ agrees locally with $B$, by compactness of $E_0$. This proves that $E$ is Nash subanalytic.
\medskip

For the proof of arc-symmetry, let $\gamma:I\to M$, $\gamma(t)=(z(t),w(t))$, be an analytic arc on a bounded open interval $I$, with $\Int(\gamma^{-1}(E))\neq\varnothing$.
If $r$ vanishes identically along $\gamma$, then $\gamma(I)\subset B$, by arc-symmetry of $B$.
Otherwise, $\Int(\gamma^{-1}(E_0))\neq\varnothing$ and we may choose a nonempty open interval $I_1\subset I$ with $\gamma(I_1)\subset E_0$. Let $J=(a,b)$ be a maximal open subinterval of $I$ for which $I_1\subset J$ and $\gamma(J)\subset E_0$.
We claim that $J=I$. For a proof by contradiction, suppose say that $b\in I$.

By compactness of $E_0$, $b\in\gamma^{-1}(E_0)$. In particular, $z(b)$ belongs to the open subset $\Phi(U)$ of $T$. Therefore, on an open interval $I_b\subset I$ centered at $b$ we have real analytic functions
\[
(s(t),x(t),y(t))\,=\,\Phi^{-1}(z(t))\,.
\]
Shrinking $I_b$ if needed, we can assume that $r(w(t))\neq0$ for all $t\in I_b\setminus\{b\}$.
The meromorphic functions
\[
h(t)=\frac{x(t)}{r(w(t))}\qquad\mathrm{and}\qquad k(t)=\frac{y(t)}{r(w(t))}
\]
have finite limits as $t\to b^-$, since $h(t)\leq\sqrt{5}$ and $k(t)\leq1$ for $t<b$. Therefore, they extend analytically to the whole interval $I_b$.

Now, the analytic function $s(t)^2+(h(t)^2-4)^2+k(t)^2-1$ vanishes on the nonempty interval $I_b\cap J$, and hence on the entire $I_b$. Moreover, $h(t)$ remains positive for $t>b$, since $h(b)\geq\sqrt{3}$. It follows that $(s(t),h(t),k(t))\in K$ throughout this interval, including at $t=b$. Consequently,
\[
\gamma(t)=\vp(s(t),h(t),k(t),w(t))\in E_0
\]
on an open interval about $b$, contradicting the maximality of $J$.
Thus, $J=I$ and $\gamma(I)\subset E_0\subset E$, proving that $E$ is $\AR$-closed in $M$.
\medskip

To prove the $\AR$-irreducibility of $E$, it suffices to show that $\overline{E_0}^\AR\supset B$, since $E_0$ is the analytic image of an $\AR$-irreducible set itself.
To this end, for each $\ve\in\{1,-1\}$, consider the analytic curve
\begin{equation}
\label{eq:gamma-ve}
\gamma_\ve(s)=(e^{is},e^{i\alpha s},e^{i\beta s},\ve)\,, \qquad s\in\R\,.
\end{equation}
When $r=0$, the map $\vp$ is independent of $h$ and $k$. Since the projection of $K$ onto the $s$-axis is $[-1,1]$, we have
\begin{equation}
\label{eq:non-an-locus}
E_0\cap B=\gamma_1([-1,1])\cup\gamma_{-1}([-1,1])\,.
\end{equation}
Every $\AR$-closed set containing $E_0\cap B$ contains both entire curves by arc-symmetry. As $1,\alpha,\beta$ are linearly independent over $\mathbb Q$, we have
\[
\overline{\gamma_\ve(\R)}=T\times\{\ve\}\,, \qquad \ve\in\{1,-1\}\,,
\]
where the closure is Euclidean. Hence,
\begin{equation}
\label{non-an-locus-closure}
\overline{E_0}^\AR\supset\overline{E_0\cap B}^\AR=B\,,
\end{equation}
as required.
\medskip

Next, consider the non-analyticity locus $\Sg(E)$ of $E$. We claim that
\begin{equation}
\label{eq:Sigma}
\Sigma(E)=E_0\cap B\,.
\end{equation}
Outside of $E_0\cap B$ the set $E$ is locally a real analytic submanifold, so it suffices to prove that $E_0\cap B\subset\Sigma(E)$.

Fix $\varepsilon\in\{1,-1\}$ and $s_0\in(-1,1)$. Near $w=\ve$, the function $r$ is a local analytic coordinate on $M$.
Consider the cross-section $E^{s_0}$ of $E$ by the coordinate hypersurface $\{s=s_0\}$ at the point $\gamma_\ve(s_0)$. In the coordinates $(x,y,r)$ centred at this point, its germ consists of the plane $\{r=0\}$ together with the lines
\[
\begin{cases}
x=hr&\\
y=kr&\,,
\end{cases}
\qquad h>0,\quad k^2=D(h)\,,
\]
where $D(h)=1-s_0^2-(h^2-4)^2$.
We shall show that every real analytic germ vanishing on this cross-section vanishes also on all the lines $\{x=hr,\,y=kr\}$ with $h<0$ and $k^2=D(h)$.

Let $g=\sum_{\nu=0}^\infty g_\nu$ be the Taylor expansion of such a germ, with $g_\nu$ homogeneous of degree $\nu$.
For each $(h,k)$ with $h>0$ and $k^2=D(h)$, we have
\[
0=g(rh,rk,r)=\sum_{\nu=0}^\infty r^\nu g_\nu(h,k,1)
\]
for all sufficiently small $r$. Hence, $g_\nu(h,k,1)=0$ for every $\nu$.

Fix $\nu$ and regard $P(h,k)=g_\nu(h,k,1)$ as a polynomial in $k$ with coefficients in $\R[h]$. Since $k^2-D(h)$ is monic of degree two in $k$, division with remainder gives
\[
 P(h,k)=Q(h,k)\left(k^2-D(h)\right)+a(h)k+b(h),
\]
where $Q\in\R[h,k]$ and $a,b\in\R[h]$.

Since $D(2)=1-s_0^2>0$, there is an open interval $I\subset(0,\infty)$ about $2$ on which $D>0$. For every $h\in I$, both values $k=\pm\sqrt{D(h)}$ give zeros of $P$. Substituting these two values into the division identity yields
\[
 a(h)\sqrt{D(h)}+b(h)=0\quad\mathrm{and}\quad -a(h)\sqrt{D(h)}+b(h)=0\,.
\]
Adding gives $2b(h)=0$, and subtracting gives $2a(h)\sqrt{D(h)}=0$.
As $D>0$ on $I$, both $a$ and $b$ vanish on $I$. Being polynomials, they vanish identically.

Thus, $k^2-D(h)$ divides $P$ in $\R[h,k]$. In particular, $g_\nu(h,k,1)=0$ whenever $k^2=D(h)$, including for $h<0$. This holds for every $\nu$, which proves our claim about $g$.

Taking $h=-2$ and $k=\sqrt{D(-2)}$, we see that every such $g$ vanishes on the germ of the line
\[
\begin{cases}
x=-2r&\\
y=\sqrt{1-s_0^2}\cdot r&\,.
\end{cases}
\]
For $r\neq0$ the ratio $x/r$ along this line is $-2$, whereas it is positive at every point of $E^{s_0}$ with $r\neq0$. Hence, the line meets $E^{s_0}$ only at the origin, and no system of real analytic equations defines the germ of $E^{s_0}$. Local defining equations for $E$ at $\gamma_\ve(s_0)$ would give such a system upon restriction to $\{s=s_0\}$. It thus follows that $\gamma_\ve(s_0)\in\Sg(E)$. Since the property of being locally real analytic is open in $E$, the set $\Sg(E)$ is closed in $E$ and contains the endpoints of both arcs as well. By ~\eqref{eq:non-an-locus}, we have therefore proved that $\Sg(E)=E_0\cap B$.
\medskip

Finally, suppose that $E=f^{-1}(0)$ for a globally subanalytic arc-analytic function $f$ on $M$. Then, the non-analyticity locus $S(f)$ contains $\Sg(E)$, since wherever $f$ is analytic it supplies a local analytic defining equation for $E$.
By~\cite[Thm.\,3.1]{KP}, $S(f)$ is an arc-symmetric subanalytic subset of $M$, and by \cite{BM}
\[
\dim S(f)\leq\dim M-2=2\,.
\]
Compactness of $M$ makes $S(f)$ globally subanalytic. Thus, $S(f)$ is $\AR$-closed and contains $\overline{\Sg(E)}^\AR$. However, by~\eqref{non-an-locus-closure} and~\eqref{eq:Sigma},
\[
\dim\overline{\Sg(E)}^\AR=\dim{B}=3\,;
\]
a contradiction.
\end{proof}
\bigskip

\begin{proposition}
\label{prop:no-local-zero-set}
There exist a globally subanalytic $\AR$-closed set $\wh{E}\subset S^9$ and a point $p\in\wh{E}$, such that $\wh{E}$ admits no globally subanalytic arc-analytic defining function in an arbitrarily small open neighbourhood of $p$ in $S^9$.
\end{proposition}

\begin{proof}
Let $M$ and $E$ be as in Proposition~\ref{prop:no-global-zero-set}.
Write $S^9\subset\R^2\times\C^4$ in coordinates $(u,t,x)$, and put
\[
L=\{(u,t)\in\R^2:u^2+5t^2=1\}\,.
\]
Consider the polynomial map
\[
\Psi:\R^2\times\C^4\longrightarrow\R^2\times\C^4\,,\qquad (u,t,q)\mapsto(u,t,tq)\,.
\]
Since $\|q\|^2=4$ for every $q\in M$, we have $u^2+t^2+\|tq\|^2=u^2+5t^2=1$ on $L\times M$.
Thus, $\Psi$ restricts to a map $\Psi:L\times M\to S^9$. Put
\[
\wh{E}=\Psi(L\times E)\,.
\]
As the analytic image of a compact real analytic manifold, $\wh{E}$ is globally subanalytic.
Its points with $t=0$ are the two poles $p_\ve=(\ve,0,0)$, $\ve\in\{1,-1\}$.
\smallskip

For $0<|t|<1/\sqrt{5}$ consider the Nash embedding
\[
\iota_t:M\longrightarrow S^9,\qquad q\mapsto(\sqrt{1-5t^2},t,tq)\,.
\]
These maps converge uniformly to the constant $p_1$ as $t\to0$, and $\iota_t^{-1}(\wh{E})=E$.
Suppose a globally subanalytic function $f$ were arc-analytic near $p_1$ and satisfied $(f^{-1}(0))_{p_1}=\wh{E}_{p_1}$.
For sufficiently small nonzero $t$ the entire embedded torus $\iota_t(M)$ lies in a neighbourhood where both properties hold.
Then, $f\circ\iota_t$ would be a globally subanalytic arc-analytic function on $M$ with zero set $E$; a contradiction.
\medskip

For the proof of arc-symmetry, let $\gamma:I\to S^9$, $\gamma(s)=(u(s),t(s),x(s))$ be an analytic arc, and suppose that $\gamma(J)\subset\wh{E}$ for a nonempty open subinterval $J\subset I$. By analytic continuation, $|x_j(s)|^2=t(s)^2$ for all $j=1,\ldots,4$ throughout its domain.
If $t\equiv0$, the arc is constant. Otherwise, the bounded quotients $x_j/t$ extend analytically across the isolated zeros of $t$. They give an analytic arc in $M$ lying in $E$ on an open subinterval, hence everywhere. Thus, the original arc $\gamma$ lies entirely in $\wh{E}$.
\end{proof}


\section{Krull dimension of globally subanalytic $\AR$-closed sets}
\label{sec:Krull-dim}

Recall that in an arbitrary Noetherian topological space $X$, the \emph{Krull dimension} of an irreducible closed set $F$, denoted $\dim_K\!F$, is defined as the supremum of lengths $l$ of the chains
\[
F=F_0\varsupsetneq F_1\varsupsetneq F_2\varsupsetneq\dots\varsupsetneq F_l
\]
of irreducible closed sets in $X$. For an arbitrary nonempty closed set $F$, its Krull dimension is the maximum of Krull dimensions of its irreducible components.
By convention, $\dim_K\!\varnothing=-\infty$.

In the semialgebraic setting, the Krull dimension of a set in the $\AR$-topology coincides with its Euclidean dimension (see~\cite{Ku,AACV}). This is also the case for the $\AR_C$-topology of $C$-semianalytic globally subanalytic arc-symmetric sets studied in~\cite{A}.

It is thus surprising that the $\AR$-irreducible set $E$ from Proposition~\ref{prop:no-global-zero-set} is of Euclidean dimension three, yet it contains (a copy of) the three-torus $(S^1)^3$ as a proper subset. Consequently, the Krull dimension of $E$ in the $\AR$-topology on $M$ is at least four. In fact, it is infinite according to the following result.

\begin{proposition}
\label{prop:Krull-dim}
Let $M$ be a connected globally subanalytic real analytic submanifold of $\R^n$. Every $\AR$-closed subset $E$ of $M$ with $\dim{E}\geq3$ has infinite Krull dimension in the $\AR$-topology on $M$.
\end{proposition}

\begin{proof}
For a real analytic curve $\eta:\R\to M$ and any nonempty open interval $J\subset\R$, arc-symmetry and analytic continuation give
\[
\overline{\eta(J)}^\AR=\overline{\eta(\R)}^\AR\,.
\]
This common closure is $\AR$-irreducible. Indeed, if $\overline{\eta(J)}^\AR=E_1\cup E_2$ for some $\AR$-closed sets $E_1,E_2$ in $M$, the inverse images $(\eta|_J)^{-1}(E_j)$ are arc-symmetric in $J$ and cover $J$, hence $(\eta|_J)^{-1}(E_j)=J$ for some $j=1,2$.
\smallskip

Let $E$ be an $\AR$-closed subset of $M$ of dimension at least three.
We shall construct in $E$ recursively an infinite strictly increasing sequence
\[
F_0\subsetneq F_1\subsetneq F_2\subsetneq\cdots\subseteq E
\]
of compact $\AR$-irreducible sets of pure dimension two.

Choose an embedded real analytic three-manifold $V\subset E$.
Every compact real analytic subset $F$ of $V$ is $\AR$-closed in $M$. Indeed, in local coordinates on $M$ in which $V$ is a coordinate subspace, the equations of $F$ in $V$ together with the equations of $V$ define $F$ in $M$. Since $F$ is compact, it is a closed real analytic subset of $M$, hence globally subanalytic and arc-symmetric.

Choose a coordinate chart $\vp_0:V\supset U\to\R^3$ on $V$. We may assume without loss of generality that $\vp_0(U)$ contains the closed unit ball. Put $\psi_0=\vp_0^{-1}$, and let $F_0=\psi_0(S^2)$. Fix an irrational number $\lambda$, and define $c:\R\to S^2$ by
\[
c(t)=(\sin t\cos(\lambda t),\ \cos t,\ \sin t\sin(\lambda t))\,,\qquad t\in\R\,.
\]
The image of $c$ is dense in $S^2$.

Set $\eta_0=\psi_0\circ c$. Since $\eta_0(\R)$ is dense in $F_0$ and $F_0$ is $\AR$-closed, $\overline{\eta_0(\R)}^\AR=F_0$. Moreover, $F_0$ is smooth and $\eta_0'(0)\neq0$ since $c'(0)=(1,0,0)$.
\medskip

Now, for the recursive construction, assume that $F\subset V$ is a compact real analytic set of pure dimension two and $\eta:\R\to F$ is real analytic with
\[
\overline{\eta(\R)}^\AR=F,\qquad \eta'(0)\neq0,\qquad\mathrm{and}\qquad \eta(0)\mathrm{\ a\ smooth\ point\ of\ }F\,.
\]
We construct another such pair $(\wt{F},\wt\eta)$ with $F\varsubsetneq\wt{F}$ as follows.

Choose analytic coordinates $(x,y,z)$ centred at $\eta(0)$ in a neighbourhood $U$ in $V$ so that $F\cap U$ is given by $y=0$ and the arc $\eta$ parametrizes a segment of the $x$-axis near $t=0$. Let $\psi$ be the inverse coordinate map. Assume without loss of generality that the domain of $\psi$ contains the cube $[-1,1]^3$ and $\psi([-1,1]\times\{(0,0)\})$ is a subarc of $\eta$.

Define
\[
p:S^2\to\R^3,\quad p(u,v,w)=(u,v,vw),\qquad P=\psi(p(S^2)),\quad \wt{F}=F\cup P\,.
\]
Setting $v=0$ shows that $P\cap F=\psi([-1,1]\times\{(0,0)\})$. Also, $\psi(0,1,0)\in P\setminus F$, so the inclusion $F\subset\wt{F}$ is strict.
In $U$, the set $\wt{F}$ is defined by the single equation
\begin{equation}
\label{eq:F}
y\left[z^2-y^2(1-x^2-y^2)\right]=0\,.
\end{equation}
Indeed, for $y\ne0$ the expression in brackets vanishes precisely when $(x,y,z/y)\in S^2$. For $y=0$, the point belongs to $F$. Outside of $P$, the set $\wt{F}$ coincides locally with $F$, by compactness of $P$. Thus, $\wt{F}$ is compact and real analytic. Equation~\eqref{eq:F} bounds its local dimension in $U$ by two. On the other hand, $F$ has pure dimension two and $P\setminus F$ is a smooth surface. Therefore, $\wt{F}$ is of pure dimension two as well.

Put $\wt\eta=\psi\circ p\circ c$. Its image is dense in $P$ in the Euclidean topology, so $\overline{\wt\eta(\R)}^\AR$ contains $P$.
As $P$ contains $\eta(J)$ for some open interval $J$ about zero, the property of analytic curves proved above gives $\wt{F}\subseteq\overline{\wt\eta(\R)}^\AR$.
Conversely, $\wt{F}$ is $\AR$-closed and contains $\wt\eta(\R)$. Hence, $\overline{\wt\eta(\R)}^\AR=\wt{F}$.

Since $c(0)=(0,1,0)$ and $p$ is an embedding on $\{v\neq0\}$ with inverse $(x,y,z)\mapsto(x,y,z/y)$ on its image, $\wt\eta(0)$ is a smooth point of $\wt{F}\setminus F$ and $\wt\eta'(0)\neq0$. This completes the proof of the proposition.
\end{proof}

\vspace{2ex}

\section*{Acknowledgements}
\label{sec:AI-use}

The author acknowledges the assistance of ChatGPT (OpenAI) in developing some of the mathematical arguments presented in this article and in improving their exposition. The author independently reconstructed and verified the suggested arguments, and takes full responsibility for the content of this article.

\bibliographystyle{amsplain}

\end{document}